\documentclass[8pt,openany]{article} 
\usepackage{amssymb}
\usepackage{graphicx}
\usepackage{amsmath}
 \usepackage{amsmath,amscd,mathrsfs}
\makeatletter
\renewcommand*\env@matrix[1][*\c@MaxMatrixCols c]{%
  \hskip -\arraycolsep
  \let\@ifnextchar\new@ifnextchar
  \array{#1}}
\makeatother

\usepackage{enumitem}
\usepackage{amsmath, amssymb, amsthm}
\usepackage{amscd} 
\usepackage{hyperref}
\usepackage[active]{srcltx}

\newtheorem{thm}{Theorem}

 \newtheorem{cor}{Corollary}
\newtheorem{lem}{Lemma} \newtheorem{rem}{Remark}
\newtheorem{prop}{Proposition}

\title{From Hermitian Line Bundle Connections to Elliptic Curves via Closed Curves}
\author{ Leonardo A. Cano
G.}
\date{\small{\it Mathematics department,Universidad Nacional de Colombia,\\
    Bogot\'a, Colombia.}}
\begin{document}
%\maketitle
 \maketitle
\begin{abstract}
We study a geometrically inspired map $\Psi_c$ from the space of $U(1)$-connections on principal circle bundles over compact surfaces to the moduli space of elliptic curves, parameterized by a closed curve $c$. By analyzing the interplay between the curvature of the connection and the topology of the curve, we establish a sharp dichotomy between the homologically trivial and non-trivial regimes. Specifically, we prove that while the holonomy exhibits strict rigidity when $c$ is null-homologous, non-trivial homology classes introduce topological degrees of freedom governed by flat holonomy cocycles, enabling a systematic exploration of the moduli space. Explicit computations in the genus-one case illustrate how connection data reconstructs complex structures and captures modular behavior.
\end{abstract}
\tableofcontents
\section{Introduction}
The interplay between differential geometry, gauge theory, and complex structures on surfaces is a recurring theme in modern mathematics. Given a principal $S^1$--bundle $\pi \colon P \to M$ over a Riemannian manifold $(M, g)$ equipped with a connection $1$--form $\varphi$, any smooth closed curve $c$ in $M$ pulls back the bundle to a smooth $2$--torus $c^*P := \pi^{-1}(c)$. Remarkably, the Riemannian metric along $c$ together with the horizontal distribution determined by $\varphi$ naturally endow $c^*P$ with a complex structure, turning it into an elliptic curve whose modular parameter $\tau \in \mathbb{H}$ is explicitly governed by the length $L$ of $c$ and its holonomy angle $\alpha$:
\begin{equation*}
\tau = \frac{-\alpha + iL}{2\pi}.
\end{equation*}
This geometric mechanism---originally inspired by Pinkall's Hopf-fibration realization of Garsia's theorem on the existence of smooth conformal embeddings of every $2$--torus $S^1 \times S^1$ into $\mathbb{R}^3$ \cite{Pinkall}, and explored in a preliminary setting in \cite{CanoEllip2}---induces a natural map $\Psi_c \colon \mathcal{A}(P) \to \mathcal{M}_{1,1} \cong \mathbb{H}/\mathrm{SL}(2,\mathbb{Z})$ from the affine space of $U(1)$--connections on $P$ to the moduli space of elliptic curves, given explicitly by
\begin{equation}\label{eq:The map}
\Psi_c(\varphi) := [c^*P] = \left[\frac{-\alpha(\varphi) + iL}{2\pi}\right],
\end{equation}
where $L > 0$ is the arc length of $c$ and $\alpha(\varphi) \in \mathbb{R}/2\pi\mathbb{Z}$ denotes the holonomy angle of the connection $\varphi$ along $c$. The purpose of this paper is to provide a self-contained framework to analyze the geometric and topological properties of $\Psi_c$, with particular emphasis on the role of the homology class $[c] \in H_1(M, \mathbb{Z})$.
\\
\\
Our main results reveal a sharp dichotomy between the homologically trivial and non-trivial regimes:
\begin{itemize}
    \item \textbf{Holonomy rigidity in the null-homologous case:} When $c$ bounds a $2$--chain in $M$ (in particular, when $M$ is simply connected), the holonomy angle $\alpha$ is rigidly constrained by the curvature $2$--form $F_\varphi$ via Stokes' theorem. For connections of prescribed curvature, this rigidity severely restricts the image of $\Psi_c$ inside the moduli space.
\item \textbf{Topological degrees of freedom for non-trivial homology classes:} When $[c] \neq 0$ in $H_1(M, \mathbb{Z})$, the holonomy angle $\alpha(\varphi)$ is no longer determined by the curvature $2$-form via Stokes' theorem. Consequently, even among connections sharing the same curvature, one can vary $\alpha(\varphi)$ freely and realize richer families of elliptic curves in $\mathcal{M}_{1,1}$.
\end{itemize}
To illustrate this framework concretely and transparently, we carry out explicit computations in the genus-one setting $M = T^2$, showing how the interplay between metric length, curvature, and flat connection cocycles reconstructs the modular geometry of elliptic curves.
\\
\\
The geometric construction of the complex torus $c^*P$ detailed in Lemma~\ref{lem: torus associated to connection} equips the moduli space of elliptic curves $\mathbb{H}/\mathrm{SL}(2,\mathbb{Z})$ with coordinates carrying a transparent differential-geometric meaning: the holonomy angle $\alpha$ and the Riemannian length $L$ of the curve $c$. As observed in~\cite{CanoEllip2}, asking when the family of elliptic curves $c^*P$ generated by varying either the curve $c$ or the connection $\varphi$ covers the entire moduli space $\mathbb{H}/\mathrm{SL}(2,\mathbb{Z})$ constitutes a natural generalization of the \emph{Garsia conjecture} (now a theorem). In~\cite{Garsia1961,Garsia}, Garsia proved that every compact Riemann surface admits a conformal algebraic (and hence smooth) embedding into Euclidean space $\mathbb{R}^3$. Focusing on genus one, Pinkall~\cite{Pinkall} gave a particularly transparent geometric realization of this result by showing that every elliptic curve arises as a \emph{Hopf torus}---namely, the preimage $\pi^{-1}(c) \subset S^3$ of a Jordan curve $c \subset S^2$ under the Hopf fibration---followed by conformal stereographic projection into $\mathbb{R}^3$.
\\
\\
From a gauge-theoretic standpoint, Pinkall's construction corresponds to the specific case of the Hopf bundle over the simply connected base $S^2$ endowed with its canonical monopole connection. In the present work, we systematically extend this correspondence to arbitrary principal $S^1$--bundles and general $U(1)$--connections over Riemannian manifolds, analyzing how the topology of the base and the homology class of $c$ govern the image of $\Psi_c$ in $\mathbb{H}/\mathrm{SL}(2,\mathbb{Z})$.
\\
\\
We will denote the complex torus constructed in Lemma~\ref{lem: torus associated to connection} by $c^*P$, loosing in the notation the fact that the complex structure depends on the Riemannian metric of the base space $M$ and on the connection of the  $U(1)$--principal bundle $\pi:P \to M$ but hoping that this will be clear from the context.
\\
\\
The paper is organized as follows. In Section~\ref{sec:preliminaries}, we review the pullback torus construction and establish the biholomorphism between $c^*P$ and $\mathbb{C}/\Lambda$. In Section~\ref{Sec:general theory}, we develop the foundational framework required to analyze the map $\Psi_c$, characterizing its restriction to the moduli space of connections of fixed curvature $\mathcal{A}_\Omega/\mathscr{G}$ in terms of cohomology via Proposition~\ref{Prop: AOmega como cohom}. Since principal $S^1$--bundles (equivalently, Hermitian line bundles) over a manifold $M$ are classified up to isomorphism by their first Chern class in $H^2(M,\mathbb{Z})$, Section~\ref{Sec:examples} constructs explicit representatives and connections across distinct geometric settings to contrast the null-homologous and non-trivial homology regimes. Specifically, we carry out this program for Euclidean space $\mathbb{R}^n$ in Section~\ref{sec: Euclidean space}, for the $2$--sphere $S^2$ in Section~\ref{sec: sphere}, and finally for the $2$--torus $T^2$ in Section~\ref{sec: torus}, where non-trivial homology classes and flat holonomy cocycles govern the modular behavior of $\Psi_c$.
%------------------------------------------------------------------------------------------
\section{Preliminaries: Complex Structures on Pullback Tori}
\label{sec:preliminaries}
To keep our exposition self-contained, we begin by recalling the construction of the complex structure on the pullback circle bundle $c^*P$, following \cite[Lemma~1]{CanoEllip2}.
\begin{lem}\label{lem: torus associated to connection}
Let $c \colon [0,L] \to M$ be a smooth Jordan curve parametrized by arc length in a Riemannian manifold $(M,g)$. Let $\pi \colon P \to M$ be a principal $S^1$--bundle equipped with a connection $1$--form $\varphi$. Then the total space $T := c^*P$ is a $2$--torus endowed with a complex structure naturally induced by $\varphi$ and $g$. Moreover, $T$ is biholomorphic to $\mathbb{C}/\Lambda$, where $\Lambda = 2\pi \mathbb{Z} + (-\alpha+iL)\mathbb{Z}$ and $\alpha \in \mathbb{R}/2\pi\mathbb{Z}$ is the holonomy angle of $c$ with respect to $\varphi$.
\end{lem}
\begin{proof}
Let $\eta \colon [0,L] \to P$ be a $\varphi$--horizontal lift of the arc-length parametrized curve $c \colon [0,L] \to M$. Since $c$ is a closed Jordan curve, $\eta(0)$ and $\eta(L)$ lie in the same fiber of $P$. Consequently, there exists a unique $\alpha \in \mathbb{R}$ modulo $2\pi\mathbb{Z}$ such that
\begin{equation*}
\eta(L) = \eta(0) \cdot e^{i\alpha}.
\end{equation*}
By definition, $e^{i\alpha} \in U(1)$ is the holonomy of $c$, and $\alpha$ is its holonomy angle.

The map $c$ extends naturally from $[0,L]$ to a smooth $L$--periodic function on $\mathbb{R}$, which we continue to denote by $c$, satisfying $c(s+mL) = c(s)$ for all $m \in \mathbb{Z}$. Similarly, its horizontal lift $\eta$ extends smoothly to $\mathbb{R}$ via the equivariance relation
\begin{equation}\label{eq:periodicidad de Chi}
\eta(s+mL) = \eta(s) \cdot e^{i\alpha m}, \qquad m \in \mathbb{Z}.
\end{equation}
Consider the smooth map $\chi \colon \mathbb{R}^2 \to P$ defined by
\begin{equation}\label{eq:coordinates P}
\chi(s_1, s_2) := \eta(s_2) \cdot e^{is_1}.
\end{equation}
Identifying $\mathbb{R}^2$ with $\mathbb{C}$ via $z = s_1 + i s_2$, equation~\eqref{eq:periodicidad de Chi} implies that $\chi$ is invariant under translation by the lattice $\Lambda := 2\pi \mathbb{Z} + (-\alpha+iL)\mathbb{Z}$. Indeed, for any $n,m \in \mathbb{Z}$,
\begin{equation*}
\chi(s_1 + 2\pi n - m\alpha,\, s_2 + mL) = \eta(s_2 + mL) \cdot e^{i(s_1 + 2\pi n - m\alpha)} = \eta(s_2) \cdot e^{is_1} = \chi(s_1, s_2).
\end{equation*}
Denoting by $[s_1+is_2]$ the equivalence class of $s_1+is_2$ in $\mathbb{C}/\Lambda$, the induced map $[s_1+is_2] \mapsto \chi(s_1,s_2)$ is a diffeomorphism from $\mathbb{C}/\Lambda$ onto $\chi(\mathbb{R}^2) = c^*P = T$. The canonical complex structure of $\mathbb{C}/\Lambda$ therefore pushes forward to a complex structure on $T$, completing the proof.
\end{proof}
%--------------------------------------------------------------------------------------------------------
\section{General theory}\label{Sec:general theory}
The primary objective of this section is to establish a self-contained, model-independent geometric framework that bridges the topology of principal $S^1$--bundles with the holonomy representation of their connections. 
%===============================================================================================
%------------------------------------------------------------------------------
\subsection{The Mapping $\Psi_c$}
\label{subsec:connections_holonomy}
Let $\pi \colon P \to M$ be a principal $S^1$--bundle over a Riemannian manifold $(M,g)$, denote by $\mathcal{A}(P)$ the affine space of $U(1)$--connection $1$--forms on $P$, and fix an oriented smooth Jordan curve $c \colon [0,L] \to M$ parametrized by arc length.
\\
\\
Recall that for two lattices $\Lambda_1, \Lambda_2 \subset \mathbb{C}$, if $z \in \mathbb{C} \setminus \{0\}$ satisfies $z\Lambda_1 = \Lambda_2$, then the map $[\tau] \mapsto [z\tau]$ defines a biholomorphism from $\mathbb{C}/\Lambda_1$ onto $\mathbb{C}/\Lambda_2$. Taking $z = (2\pi)^{-1}$, this implies that for any $\alpha_0 \in \mathbb{R}$ and $n \in \mathbb{Z}$, the lattices
\[
\Lambda'_1 := 2\pi\mathbb{Z} + (-\alpha_0 - 2\pi n + iL)\mathbb{Z} \quad \text{and} \quad \Lambda_1 := \mathbb{Z} + \left(\frac{-\alpha_0 + iL}{2\pi} - n\right)\mathbb{Z}
\]
define biholomorphic quotients $\mathbb{C}/\Lambda'_1 \cong \mathbb{C}/\Lambda_1$. We use these facts to verify that the map $\Psi_c(\varphi) = \left[\frac{-\alpha(\varphi) + iL}{2\pi}\right]$ introduced in~\eqref{eq:The map} is independent of the choice of lift.
\begin{prop}
The function $\Psi_c \colon \mathcal{A}(P) \to \mathbb{H}/\mathrm{SL}(2,\mathbb{Z})$ defined by~\eqref{eq:The map} is well-defined.
\end{prop}
\begin{proof}
Since $L > 0$, the complex number $\tau = \frac{-\alpha(\varphi) + iL}{2\pi}$ lies in the upper half-plane $\mathbb{H}$. Moreover, the holonomy angle $\alpha := \alpha(\varphi)$ associated with a connection $\varphi \in \mathcal{A}(P)$ is defined modulo $2\pi\mathbb{Z}$. Suppose that $\alpha = \alpha_0 + 2\pi n$ for some $\alpha_0 \in \mathbb{R}$ and $n \in \mathbb{Z}$. Since the parabolic matrix $T^{-n} = \begin{pmatrix} 1 & -n \\ 0 & 1 \end{pmatrix}$ belongs to $\mathrm{SL}(2,\mathbb{Z})$, we have
\[
\begin{pmatrix} 1 & -n \\ 0 & 1 \end{pmatrix} \cdot \left(\frac{-\alpha_0 + iL}{2\pi}\right) = \frac{-\alpha_0 + iL}{2\pi} - n = \frac{-\alpha + iL}{2\pi},
\]
and hence $\left[\frac{-\alpha + iL}{2\pi}\right] = \left[\frac{-\alpha_0 + iL}{2\pi}\right]$ in $\mathbb{H}/\mathrm{SL}(2,\mathbb{Z})$. Therefore, $\Psi_c(\varphi)$ does not depend on the representative chosen for $\alpha(\varphi)$.
\end{proof}
In order to understand the behavior of $\Psi_c$, in the remainder of this section we analyze the dependence of the holonomy angle $\alpha(\varphi)$ on the isomorphism class of the bundle, the choice of connection within $\mathcal{A}(P)$, and the homology class of the closed curve $c$.
\\
\\  
Recall that the category of principal $U(1)$--bundles over a smooth manifold $M$ equipped with connection $1$--forms is equivalent to the category of complex line bundles over $M$ endowed with a Hermitian metric and a metric-compatible connection (see, e.g., \cite[Chapter~1]{BGV}). Explicitly, given a Hermitian line bundle $(\pi \colon \mathcal{L} \to M, h)$ with a unitary connection $\nabla$, the associated principal $U(1)$--bundle is its unit circle subbundle $P := \{v \in \mathcal{L} : h(v,v) = 1\}$, and $\nabla$ induces a canonical connection $1$--form $\varphi_\nabla$ on $P$. From now on, we adopt this linear viewpoint and work with Hermitian line bundles and unitary connections (reserving $L$ for the Riemannian length of the base curve).
\\
\\
Let $\pi \colon \mathcal{L} \to M$ be a complex line bundle endowed with a Hermitian metric $h$ over a Riemannian manifold $(M,g)$, and let $c \colon [0,L] \to M$ be an oriented smooth Jordan curve parametrized by arc length.
\\
\\
Let $\mathscr{G}$ denote the group of global gauge transformations of the Hermitian line bundle $\pi \colon \mathcal{L} \to M$, that is, the group of smooth vector bundle automorphisms of $\mathcal{L}$ that preserve the Hermitian metric $h$. Since the fibers of $\mathcal{L}$ are one-dimensional over $\mathbb{C}$ and $U(1) \cong S^1$ is abelian, we canonically identify $\mathscr{G}$ with $C^\infty(M, S^1)$ via the group isomorphism that assigns to each $f \in C^\infty(M, S^1)$ the unitary automorphism
\begin{equation}\label{eq: identification gauge group}
v \longmapsto f(\pi(v)) \cdot v, \qquad v \in \mathcal{L}.
\end{equation}
Via the identification~\eqref{eq: identification gauge group}, the gauge group $\mathscr{G} \cong C^\infty(M,S^1)$ acts on the affine space $\mathscr{C}$ of metric connections on $\pi \colon \mathcal{L} \to M$ by
\begin{equation}\label{eq: gauge action on connect}
(g \cdot \nabla)s := g^{-1}\nabla(gs) = \nabla s + (g^{-1}dg) \otimes s,
\end{equation}
for all $g \in C^\infty(M,S^1)$, $\nabla \in \mathscr{C}$, and smooth sections $s \in \Gamma(\mathcal{L})$. Since $g$ takes values in $S^1$, the $1$--form $g^{-1}dg$ is purely imaginary (i.e., $g^{-1}dg \in i\Omega^1(M,\mathbb{R})$), which guarantees that $g \cdot \nabla$ remains compatible with the Hermitian metric $h$.
\\
\\
The following standard property of gauge transformations plays a central role in our analysis.
\begin{prop}
For every $g \in C^\infty(M,S^1)$, the purely imaginary $1$--form $g^{-1}dg$ appearing in the gauge action~\eqref{eq: gauge action on connect} has integral periods, in the sense that its integral along any smooth closed curve $c$ in $M$ belongs to $2\pi i\mathbb{Z}$.
\end{prop}
\begin{proof}
Let $c \colon [a,b] \to M$ be a smooth closed curve. Since the interval $[a,b]$ is contractible and $\mathbb{R} \to S^1$, $x \mapsto e^{ix}$, is the universal covering map, the smooth loop $g \circ c \colon [a,b] \to S^1$ admits a smooth lift $f \colon [a,b] \to \mathbb{R}$ satisfying $g(c(t)) = e^{if(t)}$ for all $t \in [a,b]$. Differentiating this relation yields
\[
c^*(g^{-1}dg) = i f'(t)\,dt.
\]
Integrating along $[a,b]$, we obtain
\[
\int_c g^{-1}dg = \int_a^b c^*(g^{-1}dg) = i\int_a^b f'(t)\,dt = i\bigl(f(b) - f(a)\bigr).
\]
Since $c$ is closed, $e^{if(b)} = g(c(b)) = g(c(a)) = e^{if(a)}$, which forces $f(b) - f(a) \in 2\pi\mathbb{Z}$. Consequently, $\int_c g^{-1}dg \in 2\pi i\mathbb{Z}$.
\end{proof}
For completeness, we include a self-contained proof of the gauge invariance of holonomy along closed curves, which holds because the structure group $U(1)$ is abelian.
\begin{prop}
Suppose that two metric connections $\nabla_1$ and $\nabla_2$ on the Hermitian line bundle $(\pi \colon \mathcal{L} \to M, h)$ lie in the same $\mathscr{G}$--orbit, i.e., there exists $g \in \mathscr{G}$ such that $\nabla_2 = g^{-1}\nabla_1 g$. Then, for any smooth closed curve $c \colon [a,b] \to M$, the holonomies of $c$ with respect to $\nabla_1$ and $\nabla_2$ coincide. In particular, their holonomy angles are equal modulo $2\pi\mathbb{Z}$.
\end{prop}
\begin{proof}
By hypothesis, $\nabla_2 = g^{-1}\nabla_1 g$ for some $g \in \mathscr{G} \cong C^\infty(M,S^1)$. Let $\tilde{c}_1, \tilde{c}_2 \colon [a,b] \to \mathcal{L}$ be horizontal lifts of $c$ with respect to $\nabla_1$ and $\nabla_2$, respectively, satisfying the same initial condition
\[
\tilde{c}_1(a) = \tilde{c}_2(a) \neq 0.
\]
Consider the smooth section $\gamma(t) := g^{-1}(c(t))\tilde{c}_1(t)$ along $c$. By definition of the gauge action, we have
\[
(\nabla_2)_{c'(t)}\gamma = g^{-1}(c(t))(\nabla_1)_{c'(t)}\tilde{c}_1 = 0,
\]
so $\gamma$ is a $\nabla_2$--horizontal lift of $c$. Since $\gamma(a) = g^{-1}(c(a))\tilde{c}_1(a) = g^{-1}(c(a))\tilde{c}_2(a)$, uniqueness of parallel transport implies that
\begin{equation}\label{eq:lift nabla2 en terminos lift n2}
\tilde{c}_2(t) = g(c(a))g^{-1}(c(t))\tilde{c}_1(t)
\end{equation}
for all $t \in [a,b]$. Let $q \in U(1)$ be the holonomy of $c$ with respect to $\nabla_1$, so that $\tilde{c}_1(b) = q\,\tilde{c}_1(a)$. Since $c$ is closed ($c(b) = c(a)$), evaluating~\eqref{eq:lift nabla2 en terminos lift n2} at $t = b$ gives
\[
\tilde{c}_2(b) = g(c(a))g^{-1}(c(b))\tilde{c}_1(b) = \tilde{c}_1(b) = q\,\tilde{c}_1(a) = q\,\tilde{c}_2(a).
\]
Thus $q$ is also the holonomy of $c$ with respect to $\nabla_2$, and hence their holonomy angles coincide modulo $2\pi\mathbb{Z}$.
\end{proof}
\begin{rem}
For an arbitrary (not necessarily closed) smooth path $c \colon [a,b] \to M$, the parallel transport transforms gauge-equivariantly via $\mathrm{PT}^{\nabla_2}_c = g(c(b))^{-1} \circ \mathrm{PT}^{\nabla_1}_c \circ g(c(a))$. When $c$ is closed, $c(a) = c(b)$ and the commutativity of $U(1)$ causes the endpoint factors to cancel, yielding the invariance of the holonomy.
\end{rem}
As an immediate consequence of the previous proposition, $\Psi_c$ is invariant under the action of the gauge group.
\begin{cor}
Let $\Psi_c$ be the map defined in~\eqref{eq:The map}. For any metric connection $\nabla \in \mathscr{C}$ and any gauge transformation $g \in \mathscr{G}$,
\[
\Psi_c(g^{-1}\nabla g) = \Psi_c(\nabla).
\]
In particular, $\Psi_c$ descends to a well-defined map on the gauge orbit space $\mathscr{C}/\mathscr{G}$, and hence on $\mathcal{A}_\Omega/\mathscr{G}$ for any fixed curvature $2$--form $\Omega$.
\end{cor}
Recall that $\mathscr{C}$ denotes the affine space of metric connections on the Hermitian line bundle $\pi \colon \mathcal{L} \to M$. By Chern--Weil theory, the curvature $2$--form $F^\nabla \in \Omega^2(M,i\mathbb{R})$ of every metric connection $\nabla \in \mathscr{C}$ represents the same real cohomology class via $\frac{i}{2\pi}[F^\nabla] = c_1(\mathcal{L}) \in H^2_{\mathrm{dR}}(M)$. Consequently, $\mathscr{C}$ decomposes as a disjoint union over the curvature $2$--forms representing $c_1(\mathcal{L})$:
\[
\mathscr{C} = \bigsqcup_{\frac{i}{2\pi}\Omega \in c_1(\mathcal{L})} \mathscr{A}_{\Omega},
\]
where
\begin{equation}\label{eq: fiber Omega}
\mathscr{A}_{\Omega} := \{\nabla \in \mathscr{C} : F^\nabla = \Omega\}.
\end{equation}
Since the structure group $U(1)$ is abelian, the curvature is gauge-invariant ($F^{g\cdot\nabla} = F^\nabla$ for all $g \in \mathscr{G}$). Hence, each fiber $\mathscr{A}_{\Omega}$ is $\mathscr{G}$--invariant, inducing the decomposition
\[
\mathscr{C}/\mathscr{G} = \bigsqcup_{\frac{i}{2\pi}\Omega \in c_1(\mathcal{L})} \bigl(\mathscr{A}_{\Omega}/\mathscr{G}\bigr).
\]

The following proposition characterizes the behavior of the holonomy along $c$ restricted to a fixed curvature fiber $\mathscr{A}_{\Omega}$, revealing the sharp dichotomy governed by the homology class of $c$.

\begin{prop}\label{prop: homology of c and GC}
Let $(\pi \colon \mathcal{L} \to M, h)$ be a Hermitian line bundle and fix an admissible curvature $2$--form $\Omega \in \Omega^2(M,i\mathbb{R})$. For any oriented smooth Jordan curve $c \colon [a,b] \to M$, the holonomy map $\mathrm{Hol}_c \colon \mathscr{A}_{\Omega} \to U(1)$ satisfies:
\begin{enumerate}
    \item If $[c] = 0 \in H_1(M, \mathbb{Z})$, then $\mathrm{Hol}_c$ is constant on $\mathscr{A}_{\Omega}$ with value $\exp\bigl(-\int_\Sigma \Omega\bigr)$ (up to orientation convention, $\exp\bigl(\int_\Sigma \Omega\bigr)$), where $\Sigma$ is any smooth $2$--chain in $M$ with $\partial \Sigma = c$.
    \item If $[c] \neq 0 \in H_1(M, \mathbb{R})$ (i.e., $[c]$ is a non-torsion class in $H_1(M, \mathbb{Z})$), then $\mathrm{Hol}_c \colon \mathscr{A}_{\Omega} \to U(1)$ is surjective.
\end{enumerate}
\end{prop}

\begin{proof}
To prove~(1), suppose that $[c] = 0 \in H_1(M, \mathbb{Z})$, so that $c = \partial \Sigma$ for some smooth $2$--chain $\Sigma$ in $M$. Since $H^2(\Sigma, \mathbb{Z}) = 0$ for any compact orientable surface with non-empty boundary (or working directly with a trivialization over $\Sigma$), the pullback bundle over $\Sigma$ is trivial and any connection $\nabla \in \mathscr{A}_\Omega$ is represented globally on $\Sigma$ by a connection $1$--form $A \in \Omega^1(\Sigma, i\mathbb{R})$ with $dA = \Omega|_{\Sigma}$. By Stokes' theorem,
\[
\mathrm{Hol}_c(\nabla) = \exp\left(-\int_c A\right) = \exp\left(-\int_{\partial\Sigma} A\right) = \exp\left(-\int_\Sigma \Omega\right),
\]
which depends solely on $\Omega$ and $\Sigma$, and is therefore constant across $\mathscr{A}_\Omega$.

To prove~(2), fix a reference connection $\nabla_1 \in \mathscr{A}_\Omega$. Any other metric connection $\nabla_2 \in \mathscr{C}$ can be written as $\nabla_2 = \nabla_1 + i\eta$ for a unique real $1$--form $\eta \in \Omega^1(M,\mathbb{R})$. Let $\tilde{c}_1 \colon [a,b] \to \mathcal{L}$ be a $\nabla_1$--horizontal lift of $c$ with $\tilde{c}_1(a) \neq 0$. Setting $\tilde{c}_2(t) := \exp\bigl(-i\int_a^t c^*\eta\bigr)\tilde{c}_1(t)$, we obtain
\[
(\nabla_2)_{c'(t)}\tilde{c}_2 = \exp\left(-i\int_a^t c^*\eta\right)\bigl(-i\eta(c'(t))\tilde{c}_1(t) + (\nabla_1)_{c'(t)}\tilde{c}_1 + i\eta(c'(t))\tilde{c}_1(t)\bigr) = 0,
\]
so $\tilde{c}_2$ is the $\nabla_2$--horizontal lift of $c$ with $\tilde{c}_2(a) = \tilde{c}_1(a)$. Evaluating at $t = b$ yields the fundamental variational formula
\begin{equation}\label{eq:Holonomies different connections}
\mathrm{Hol}_c(\nabla_2) = \mathrm{Hol}_c(\nabla_1)\exp\left(-i\int_c \eta\right).
\end{equation}
Now, since $F^{\nabla_2} = F^{\nabla_1} + i\,d\eta$, the condition $\nabla_2 \in \mathscr{A}_\Omega$ holds if and only if $d\eta = 0$, i.e., $\eta$ is closed. Because $[c] \neq 0$ in $H_1(M,\mathbb{R})$, de Rham's theorem implies that the integration pairing $[\eta] \mapsto \int_c \eta$ is a non-zero linear functional on $H^1_{\mathrm{dR}}(M)$. Hence, for every $r \in \mathbb{R}$, there exists a closed $1$--form $\eta \in \Omega^1(M,\mathbb{R})$ such that $\int_c \eta = r$. Setting $\nabla_2 = \nabla_1 + i\eta \in \mathscr{A}_\Omega$ in~\eqref{eq:Holonomies different connections}, we see that $\mathrm{Hol}_c(\nabla_2) = \mathrm{Hol}_c(\nabla_1)e^{-ir}$ sweeps out all of $U(1)$ as $r$ varies over $\mathbb{R}$.
\end{proof}
Proposition~\ref{prop: homology of c and GC} yields the central structural consequence of this paper for the generalized Garsia problem. Recall that while Garsia~\cite{Garsia1961, Garsia} established the existence of smooth conformal embeddings into $\mathbb{R}^3$ for every compact Riemann surface, Pinkall~\cite{Pinkall} realized every elliptic curve as a Hopf torus $\pi^{-1}(c) \subset S^3$ by varying the base curve $c \subset S^2$ while keeping the standard Hopf connection fixed. As observed in~\cite{CanoEllip2}, extending this viewpoint to an arbitrary Hermitian line bundle $(\pi \colon \mathcal{L} \to M, h)$ over a Riemannian manifold $(M,g)$ leads to the \emph{generalized Garsia problem}: determining when the modular map $\Psi_c$ is surjective onto $\mathbb{H}/\mathrm{SL}(2,\mathbb{Z})$ as one varies the connection $\nabla$, the base curve $c$, or the background metric $g$. The following theorem shows that the answer splits sharply according to the homology class of $c$.
\begin{thm}\label{thm:dichotomy_Garsia}
Let $(\pi \colon \mathcal{L} \to M, h)$ be a Hermitian line bundle over a Riemannian manifold $(M,g)$, fix an admissible curvature $2$--form $\Omega \in \Omega^2(M,i\mathbb{R})$, and let $c \colon [0,L] \to M$ be an oriented smooth Jordan curve of Riemannian length $L > 0$.
\begin{enumerate}
    \item \textbf{(Homological rigidity)} If $[c] = 0 \in H_1(M, \mathbb{Z})$ with $c = \partial \Sigma$, then $\Psi_c(\mathscr{A}_\Omega/\mathscr{G})$ reduces to a single point in $\mathbb{H}/\mathrm{SL}(2,\mathbb{Z})$, corresponding to the elliptic curve
    \[
    \mathbb{C}\Big/\Bigl(2\pi\mathbb{Z} + \bigl(-\alpha_\Omega + iL\bigr)\mathbb{Z}\Bigr),
    \]
    where $\exp(-i\alpha_\Omega) = \exp\bigl(-\int_\Sigma \Omega\bigr)$. In particular, varying the connection within $\mathscr{A}_\Omega$ leaves the conformal class of $c^*P$ invariant; modifying $\Psi_c$ requires changing the curve $c$, altering the Riemannian length $L$, or changing the curvature form $\Omega$.
    \item \textbf{(Topological flexibility)} If $[c] \neq 0 \in H_1(M, \mathbb{R})$, then the image $\Psi_c(\mathscr{A}_\Omega/\mathscr{G})$ sweeps out the entire horizontal geodesic segment
    \[
    \left\{ \left[x + i\frac{L}{2\pi}\right] \in \mathbb{H}/\mathrm{SL}(2,\mathbb{Z}) : x \in \mathbb{R} \right\}.
    \]
    Consequently, if in addition the Riemannian metric $g$ is allowed to vary by conformal rescalings $g \mapsto \lambda^2 g$ ($\lambda > 0$) so that $L$ ranges over $(0,\infty)$, the map $([\nabla], \lambda) \mapsto \Psi_c(\nabla)$ is surjective onto $\mathbb{H}/\mathrm{SL}(2,\mathbb{Z})$ for a \emph{fixed} curve $c$.
\end{enumerate}
\end{thm}

\begin{proof}
By Lemma~\ref{lem: torus associated to connection} and~\eqref{eq:The map}, $\Psi_c(\nabla) = \left[\frac{-\alpha(\nabla) + iL}{2\pi}\right]$, where $e^{-i\alpha(\nabla)} = \mathrm{Hol}_c(\nabla)$. Both statements follow immediately from Proposition~\ref{prop: homology of c and GC}: in case~(1), $\mathrm{Hol}_c$ is constant on $\mathscr{A}_\Omega$, fixing $\alpha(\nabla) \equiv \alpha_\Omega \pmod{2\pi\mathbb{Z}}$; in case~(2), $\mathrm{Hol}_c(\mathscr{A}_\Omega) = U(1)$, so $-\frac{\alpha(\nabla)}{2\pi}$ ranges over all of $\mathbb{R}/\mathbb{Z}$ while the imaginary part $\frac{L}{2\pi}$ remains fixed. Rescaling the metric by $\lambda^2 g$ multiplies the arc length $L$ by $\lambda$ without changing the curvature or the holonomy of $\nabla$, allowing $\frac{\lambda L}{2\pi}$ to attain every positive real value.
\end{proof}
\begin{rem}[Geometric interpretation for classical Hopf tori]
Theorem~\ref{thm:dichotomy_Garsia}(1) clarifies the geometric mechanism underlying Pinkall's construction on $S^2$. Since $H_1(S^2,\mathbb{Z}) = 0$, every Jordan curve $c \subset S^2$ bounds a disk $\Sigma \subset S^2$. For the standard Hopf connection on the round sphere, the curvature $2$--form $\Omega$ is a constant multiple of the Riemannian area form, so homological rigidity locks the holonomy angle $\alpha_\Omega$ (modulo $2\pi\mathbb{Z}$) directly to the enclosed area $A = \mathrm{Area}(\Sigma)$. Thus, changing the connection within $\mathscr{A}_\Omega$ leaves $\Psi_c$ unchanged; to realize all elliptic curves as Hopf tori over $S^2$, one must vary the curve $c$ so as to sweep through all admissible pairs $(A,L)$ of enclosed area and arc length. As Pinkall showed, the realizable pairs $(A,L)$ on $S^2$ are governed by the spherical isoperimetric inequality, whose image in $\mathbb{H}$ covers a full fundamental domain of $\mathbb{H}/\mathrm{SL}(2,\mathbb{Z})$. By contrast, when $H_1(M,\mathbb{R}) \neq 0$, flat holonomy degrees of freedom decouple the horizontal modular coordinate $\mathrm{Re}(\tau)$ from the enclosed area.
\end{rem}
Beyond the fixed-curvature, fixed-curve setting of Theorem~\ref{thm:dichotomy_Garsia}, the modular map $\Psi_c$ obeys simple transformation laws under independent variations of the connection and of the base curve within its homology class. We record both laws explicitly, as they govern how the explicit calculations in Section~\ref{Sec:examples} extend to arbitrary connections and curves.

\begin{prop}[Transformation laws for $\Psi_c$]\label{prop:transformation_laws}
Let $(\pi \colon \mathcal{L} \to M, h)$ be a Hermitian line bundle over a Riemannian manifold $(M,g)$.
\begin{enumerate}
    \item \textbf{(Variation of connection)} Let $c \colon [0,L] \to M$ be an oriented smooth Jordan curve of length $L$, and let $\nabla_1, \nabla_2 \in \mathscr{C}$ be any two metric connections (not necessarily of the same curvature) related by $\nabla_2 = \nabla_1 + i\eta$ with $\eta \in \Omega^1(M,\mathbb{R})$. If $\Psi_c(\nabla_1) = [\tau_1]$, then
    \begin{equation}\label{eq:Psi_change_connection}
    \Psi_c(\nabla_2) = \left[\tau_1 - \frac{1}{2\pi}\int_c \eta\right].
    \end{equation}
    \item \textbf{(Variation within a homology class)} Fix a metric connection $\nabla \in \mathscr{C}$ with curvature $2$--form $\Omega \in \Omega^2(M,i\mathbb{R})$. Suppose that $c_1$ and $c_2$ are oriented smooth Jordan curves of lengths $L_1$ and $L_2$, respectively, representing the same homology class $[c_1] = [c_2] \in H_1(M,\mathbb{Z})$, so that $c_1 - c_2 = \partial\Sigma$ for a smooth $2$--chain $\Sigma$ in $M$. Then
    \begin{equation}\label{eq:homologous curves}
    \mathrm{Hol}_{c_1}(\nabla) = \exp\left(-\int_\Sigma \Omega\right)\mathrm{Hol}_{c_2}(\nabla).
    \end{equation}
    In particular, if $\Psi_{c_2}(\nabla) = [\tau_2]$, then
    \begin{equation}\label{eq:Psi_homologous_curves}
    \Psi_{c_1}(\nabla) = \left[\tau_2 - \frac{i}{2\pi}\int_\Sigma \Omega + i\frac{L_1 - L_2}{2\pi}\right].
    \end{equation}
\end{enumerate}
\end{prop}

\begin{proof}
For~(1), formula~\eqref{eq:Holonomies different connections} holds for any two metric connections $\nabla_1, \nabla_2 \in \mathscr{C}$ regardless of whether $d\eta = 0$. Writing $\mathrm{Hol}_c(\nabla_1) = e^{-i\alpha_1}$, we obtain $\mathrm{Hol}_c(\nabla_2) = e^{-i(\alpha_1 + \int_c \eta)}$, so the holonomy angle shifts by $\alpha_2 \equiv \alpha_1 + \int_c \eta \pmod{2\pi\mathbb{Z}}$. Substituting this into~\eqref{eq:The map} yields~\eqref{eq:Psi_change_connection}.

For~(2), because $U(1)$ is abelian, holonomy is multiplicative under concatenation and inversion of curves, so $\mathrm{Hol}_{c_1}(\nabla)\,\mathrm{Hol}_{c_2}(\nabla)^{-1} = \mathrm{Hol}_{c_1 - c_2}(\nabla) = \mathrm{Hol}_{\partial\Sigma}(\nabla)$. Applying Proposition~\ref{prop: homology of c and GC}(1) to the boundary $\partial\Sigma$ gives $\mathrm{Hol}_{\partial\Sigma}(\nabla) = \exp\bigl(-\int_\Sigma \Omega\bigr)$, which proves~\eqref{eq:homologous curves}. Since $\Omega$ takes values in $i\mathbb{R}$, writing $\int_\Sigma \Omega = -i\theta_\Sigma$ with $\theta_\Sigma \in \mathbb{R}$ shows that $\alpha_{c_1}(\nabla) \equiv \alpha_{c_2}(\nabla) + \theta_\Sigma \pmod{2\pi\mathbb{Z}}$. Combining this phase shift with the length change $L_2 \mapsto L_1$ in~\eqref{eq:The map} immediately gives~\eqref{eq:Psi_homologous_curves}.
\end{proof}
In Section~\ref{Sec:examples}, we analyze several explicit geometries by selecting a canonical Jordan curve $c$ in each homology class (where such a representative exists) and computing $\Psi_c$ explicitly; Proposition~\ref{prop:transformation_laws}(2) ensures that the value of $\Psi_{c'}$ on any homologous Jordan curve $c'$ is completely determined by the curvature flux $\int_\Sigma \Omega$ and the arc length of $c'$.
\\
\\
As noted in~\cite[p.~50]{DonaldsonKronheimer}, the curvature assignment $\nabla \mapsto F^\nabla$ fibers the space of metric connections over the admissible curvature $2$--forms, with fibers whose gauge-equivalence classes identify with $H^1(M,\mathbb{R})/H^1(M,\mathbb{Z})$. For completeness, we make this identification explicit in our setting.

Fix a reference connection $\nabla_0 \in \mathscr{A}_\Omega$ with curvature $\Omega := F^{\nabla_0}$. Since the difference of any two metric connections on $(\pi \colon \mathcal{L} \to M, h)$ is a purely imaginary $1$--form and $F^{\nabla_0 + \omega} = F^{\nabla_0} + d\omega$, the curvature fiber $\mathscr{A}_\Omega$ defined in~\eqref{eq: fiber Omega} is given explicitly by
\[
\mathscr{A}_{\Omega} = \{\nabla_0 + \omega : \omega \in \Omega^1(M, i\mathbb{R}), \ d\omega = 0\}.
\]
Under the gauge action~\eqref{eq: gauge action on connect}, two connections $\nabla_1, \nabla_2 \in \mathscr{A}_\Omega$ lie in the same $\mathscr{G}$--orbit if and only if $\nabla_2 - \nabla_1 = g^{-1}dg$ for some $g \in C^\infty(M, U(1))$. In particular, if $\nabla_2 - \nabla_1 = i\,df$ is exact with $f \in C^\infty(M,\mathbb{R})$, then $\nabla_1$ and $\nabla_2$ are gauge-equivalent via $g := e^{if} \in C^\infty(M, U(1))$. Identifying $H^1(M, 2\pi i\mathbb{Z})$ with its canonical image in $H^1_{\mathrm{dR}}(M; i\mathbb{R}) \cong H^1(M, i\mathbb{R})$ consisting of de Rham classes with periods in $2\pi i\mathbb{Z}$, we obtain the following parameterization.

\begin{prop}\label{Prop: AOmega como cohom}
Let $\nabla_0 \in \mathscr{A}_\Omega$ be a fixed reference connection. The map
\begin{equation}\label{eq: biyection coh and connec}
\Phi \colon \frac{H^1(M, i\mathbb{R})}{H^1(M, 2\pi i\mathbb{Z})} \longrightarrow \mathscr{A}_{\Omega}/\mathscr{G}, \qquad \Phi([\omega]) := [\nabla_0 + \omega],
\end{equation}
is a bijection (and an isomorphism of affine tori when $M$ is compact).
\end{prop}

\begin{proof}
To see that $\Phi$ is well-defined and injective, let $\omega_1, \omega_2 \in \Omega^1(M, i\mathbb{R})$ be closed $1$--forms and set $\eta := \omega_2 - \omega_1$. Then $\nabla_0 + \omega_1$ and $\nabla_0 + \omega_2$ lie in the same $\mathscr{G}$--orbit if and only if $\eta = g^{-1}dg$ for some $g \in C^\infty(M, U(1))$.

If $\eta = g^{-1}dg$ for some $g \in C^\infty(M, U(1))$, Proposition~2 implies that $\int_c \eta \in 2\pi i\mathbb{Z}$ for every smooth closed curve $c$ in $M$; by de Rham's theorem, this means precisely that $[\omega_2] - [\omega_1] = [\eta] \in H^1(M, 2\pi i\mathbb{Z})$. Conversely, suppose that $[\eta] \in H^1(M, 2\pi i\mathbb{Z})$, so that $\int_c \eta \in 2\pi i\mathbb{Z}$ for every smooth loop $c$. Assuming without loss of generality that $M$ is connected (otherwise proceed on each connected component), fix a base point $x_0 \in M$ and define $g \colon M \to U(1)$ by
\[
g(x) := \exp\left(\int_{\gamma_x} \eta\right),
\]
where $\gamma_x$ is any smooth path from $x_0$ to $x$. Because $\eta$ is closed and its periods over closed loops lie in $2\pi i\mathbb{Z}$, the integral $\int_{\gamma_x} \eta$ is independent of the choice of path $\gamma_x$ modulo $2\pi i\mathbb{Z}$, so $g \in C^\infty(M, U(1))$ is well-defined and smooth. Differentiating gives $g^{-1}dg = \eta$, whence $[\nabla_0 + \omega_2] = [\nabla_0 + \omega_1]$ in $\mathscr{A}_\Omega/\mathscr{G}$. Thus $\Phi$ is well-defined and injective. Finally, surjectivity is immediate since every $\nabla \in \mathscr{A}_\Omega$ has the form $\nabla = \nabla_0 + \omega$ for the closed $1$--form $\omega := \nabla - \nabla_0 \in \Omega^1(M, i\mathbb{R})$.
\end{proof}
In the next section, we use the parameterization~\eqref{eq: biyection coh and connec} to compute explicitly the map induced by $\Psi_c$ on the gauge orbit space $\mathscr{A}_{\Omega}/\mathscr{G}$---the moduli space of metric connections with fixed curvature $2$--form $\Omega$---across several model geometries.

It is worth placing Proposition~\ref{Prop: AOmega como cohom} in a broader geometric context. In his seminal work~\cite{Donaldson}, Donaldson studied moduli spaces of connections (specifically, anti-self-dual connections) on principal bundles with non-abelian structure groups such as $\mathrm{SU}(2)$ to establish groundbreaking results on the smooth topology of simply connected four-dimensional manifolds. From this perspective, Proposition~\ref{Prop: AOmega como cohom} may be viewed as a prototypical abelian counterpart of those moduli spaces. For the interested reader, the monograph~\cite{DonaldsonKronheimer} provides a comprehensive treatment of the geometry of gauge-theoretic moduli spaces in the non-abelian setting and their applications to $4$--manifold topology.
%------------------------------------------------------------------------------------------------------------------
%------------------------------------------------------------------------------------------------------------------
%------------------------------------------------------------------------------------------------------------------
\subsection{Construction of Line Bundles via Universal Cover Cocycles}\label{Sec:general th constuct line b}
In the of the examples in Section~\ref{Sec:examples} (such as flat tori $T^n = \mathbb{R}^n/\mathbb{Z}^n$), the base manifold $M$ admits a universal covering $\pi_{\tilde{M}} \colon \tilde{M} \to M$ satisfying $H^2(\tilde{M}, \mathbb{Z}) = 0$. Let $\Gamma := \pi_1(M)$ act freely and properly discontinuously on $\tilde{M}$ by deck transformations. Since $H^2(\tilde{M}, \mathbb{Z}) = 0$, the first Chern class of the pullback bundle $\pi_{\tilde{M}}^*\mathcal{L} \to \tilde{M}$ vanishes, so $\pi_{\tilde{M}}^*\mathcal{L}$ is topologically trivial.
\\
\\
Fixing a global unitary trivialization $\Phi \colon \tilde{M} \times \mathbb{C} \xrightarrow{\sim} \pi_{\tilde{M}}^*\mathcal{L}$ (where $\tilde{M} \times \mathbb{C}$ carries the standard Hermitian fiber metric), the canonical lift of the deck action $\gamma \cdot (\tilde{x}, v) := (\gamma \tilde{x}, v)$ on $\pi_{\tilde{M}}^*\mathcal{L} \subset \tilde{M} \times \mathcal{L}$ pulls back via $\Phi$ to a unitary $\Gamma$--action on $\tilde{M} \times \mathbb{C}$ of the form
\begin{equation}\label{eq general cocycle}
\gamma \cdot (\tilde{x}, z) := \bigl(\gamma \tilde{x},\, f_\gamma(\tilde{x})z\bigr), \qquad (\tilde{x}, z) \in \tilde{M} \times \mathbb{C},
\end{equation}
for a unique family of smooth maps $\{f_\gamma\}_{\gamma \in \Gamma} \subset C^\infty(\tilde{M}, U(1))$. Associativity of the $\Gamma$--action, $(\gamma_1\gamma_2)\cdot(\tilde{x},z) = \gamma_1\cdot\bigl(\gamma_2\cdot(\tilde{x},z)\bigr)$, immediately yields the $1$--cocycle identity
\begin{equation}\label{eq: cocycle cond}
f_{\gamma_1 \gamma_2}(\tilde{x}) = f_{\gamma_1}(\gamma_2 \tilde{x})\,f_{\gamma_2}(\tilde{x}), \qquad \forall\,\gamma_1, \gamma_2 \in \Gamma,\ \tilde{x} \in \tilde{M},
\end{equation}
and the quotient map $\pi_{\tilde{M}}^*\mathcal{L} \to \mathcal{L}$ descends to an isomorphism of Hermitian line bundles $(\tilde{M} \times \mathbb{C})/\Gamma \cong \mathcal{L}$.
\\
\\
Under the isomorphism $\mathcal{L} \cong (\tilde{M} \times \mathbb{C})/\Gamma$, smooth sections $s \in \Gamma(M, \mathcal{L})$ identify bijectively with smooth \emph{$\Gamma$--equivariant} maps $\tilde{s} \colon \tilde{M} \to \mathbb{C}$ satisfying
\begin{equation}\label{eq: equivariant sections}
\tilde{s}(\gamma\tilde{x}) = f_\gamma(\tilde{x})\,\tilde{s}(\tilde{x}), \qquad \forall\,\gamma \in \Gamma,\ \tilde{x} \in \tilde{M}.
\end{equation}
Accordingly, metric connections $\nabla$ on $(\mathcal{L}, h)$ correspond bijectively to unitary connections $\tilde{\nabla} = d + i\tilde{A}$ on $\tilde{M} \times \mathbb{C}$ ($\tilde{A} \in \Omega^1(\tilde{M}, \mathbb{R})$) that preserve the space of $\Gamma$--equivariant sections whenever evaluated along $\Gamma$--invariant vector fields $\tilde{X}$ on $\tilde{M}$ (i.e., $\tilde{X}_{\gamma\tilde{x}} = d\gamma_{\tilde{x}}(\tilde{X}_{\tilde{x}})$). Imposing the equivariance relation $(\tilde{\nabla}_{\tilde{X}}\tilde{s})(\gamma\tilde{x}) = f_\gamma(\tilde{x})(\tilde{\nabla}_{\tilde{X}}\tilde{s})(\tilde{x})$ for all such $\tilde{s}$ and $\tilde{X}$ yields the transformation law
\begin{equation}\label{eq: connection general theory}
\gamma^*\tilde{A} = \tilde{A} + i\,f_\gamma^{-1}df_\gamma, \qquad \forall\,\gamma \in \Gamma.
\end{equation}
Since $\{f_\gamma\}_{\gamma \in \Gamma}$ takes values in $U(1)$, the standard Hermitian product on $\mathbb{C}$ is $\Gamma$--invariant and descends to the fiber metric $h$ on $\mathcal{L}$; moreover, because $\tilde{A}$ is real-valued, $\tilde{\nabla} = d + i\tilde{A}$ preserves this product and therefore descends to a metric connection $\nabla$ on $(\mathcal{L}, h)$.
\\
\\
The curvature $2$--form $F^\nabla = i\,d\tilde{A}$ is $\Gamma$--invariant and descends directly to $M$, with first Chern class $c_1(\mathcal{L}) = \bigl[-\frac{1}{2\pi}d\tilde{A}\bigr] \in H^2_{\mathrm{dR}}(M)$. Finally, if $c \colon [0,L] \to M$ is a closed curve and $\tilde{c} \colon [0,L] \to \tilde{M}$ is a lift satisfying $\tilde{c}(L) = \gamma\tilde{c}(0)$ for some $\gamma \in \Gamma$, parallel transport in $\tilde{M} \times \mathbb{C}$ combined with the identification~\eqref{eq general cocycle} gives the explicit holonomy formula
\begin{equation}\label{eq:Holonomy gral}
\mathrm{Hol}_c(\nabla) = f_\gamma(\tilde{c}(0))^{-1}\exp\left(-i\int_{\tilde{c}} \tilde{A}\right).
\end{equation}
%-------------------------------------------------------------------------------------------
\section{Examples}\label{Sec:examples}
The modular map $\Psi_c$ defined in~\eqref{eq:The map} depends on four geometric ingredients:
\begin{itemize}
    \item a Riemannian manifold $(M,g)$;
    \item a Hermitian line bundle $(\pi \colon \mathcal{L} \to M, h)$ (with associated principal $U(1)$--bundle $P$);
    \item an oriented smooth Jordan curve $c \colon [a,b] \to M$; and
    \item a metric connection $\nabla \in \mathscr{C}$ on $\mathcal{L}$, which serves as the variable of $\Psi_c$.
\end{itemize}
Although the notation $\Psi_c$ explicitly displays only the curve $c$ and suppresses the dependence on $(M,g)$ and $(\mathcal{L},h)$, the ambient geometry will always be clear from the context in each example below.

In each case, we fix $(M,g)$, the Hermitian line bundle $\mathcal{L}$, and a representative Jordan curve $c$ (in each primitive homology class, as well as the trivial class, when $H_1(M,\mathbb{Z}) \neq 0$, justified by Proposition~\ref{prop:transformation_laws}(2)), and we analyze the induced map $\Psi_c \colon \mathscr{A}_{\Omega}/\mathscr{G} \to \mathbb{H}/\mathrm{SL}(2,\mathbb{Z})$ on the moduli space of metric connections with fixed curvature $2$--form $\Omega$, making systematic use of the cohomological parameterization~\eqref{eq: biyection coh and connec}.

These three model geometries are chosen because they isolate the distinct topological mechanisms governing Theorem~\ref{thm:dichotomy_Garsia}. In Sections~\ref{sec: Euclidean space} and~\ref{sec: sphere}, we summarize and reinterpret in our cohomological framework the results obtained in~\cite{CanoEllip2} for Euclidean spaces $\mathbb{R}^n$ (where both $H^1$ and $H^2$ vanish) and the two-sphere $S^2$ (where $H^1(S^2,\mathbb{R}) = 0$ but $H^2(S^2,\mathbb{Z}) \cong \mathbb{Z}$ admits nontrivial bundles subject to homological rigidity). In Section~\ref{sec: torus}, we carry out a detailed analysis of the two-torus $T^2$, the simplest compact manifold with $H_1(M,\mathbb{R}) \neq 0$, where nontrivial flat holonomy moduli interact with arbitrary first Chern classes $c_1(\mathcal{L}) \in \mathbb{Z}$.
%------------------------------------------------------------------------------------------------%------------------------------------------------------------------------------------------------
%------------------------------------------------------------------------------------------------
%------------------------------------------------------------------------------------------------
%------------------------------------------------------------------------------------------------
%------------------------------------------------------------------------------------------------
%------------------------------------------------------------------------------------------------
\subsection{Euclidean space}\label{sec: Euclidean space}
Since $\mathbb{R}^n$ is contractible, every principal $U(1)$--bundle (and every Hermitian line bundle) over $\mathbb{R}^n$ is topologically trivial. In a global trivialization $(x_1,\ldots,x_n, e^{i\theta}) \in \mathbb{R}^n \times S^1$ of the trivial principal bundle $P := \mathbb{R}^n \times S^1 \to \mathbb{R}^n$, any connection $1$--form $\varphi \in \Omega^1(P,\mathbb{R})$ takes the form
\begin{equation}\label{eq:connection Rn}
\varphi = d\theta + A, \qquad A := \sum_{i=1}^n a_i\,dx_i \in \Omega^1(\mathbb{R}^n,\mathbb{R}),
\end{equation}
where $a_1, \dots, a_n \in C^\infty(\mathbb{R}^n,\mathbb{R})$, corresponding to the metric connection $\nabla = d + iA$ on the associated trivial Hermitian line bundle $\mathcal{L} = \mathbb{R}^n \times \mathbb{C}$. The curvature $2$--form of $\nabla$ is $\Omega = F^\nabla = i\,dA$ (equivalently, $dA$ in real principal-bundle conventions).

Because $H^1(\mathbb{R}^n, i\mathbb{R}) = 0$, the cohomology torus $\frac{H^1(\mathbb{R}^n, i\mathbb{R})}{H^1(\mathbb{R}^n, 2\pi i\mathbb{Z})}$ is trivial. By Proposition~\ref{Prop: AOmega como cohom}, the gauge orbit space $\mathscr{A}_{\Omega}/\mathscr{G}$ reduces to a single point; that is, modulo the action of the gauge group $\mathscr{G}$, there is a unique metric connection on $\mathcal{L}$ with a given curvature $2$--form $\Omega$. Furthermore, since $H_1(\mathbb{R}^n,\mathbb{Z}) = 0$, every Jordan curve $c \subset \mathbb{R}^n$ is homologically trivial, placing Euclidean space firmly in the rigid regime of Theorem~\ref{thm:dichotomy_Garsia}(1).

As observed in~\cite[Proposition~1]{CanoEllip2}, for $n = 3$ the holonomy angle along a Jordan curve admits a direct physical interpretation as a magnetic flux. We recall this result in the notation of~\cite{CanoEllip2} (where the horizontal lift condition $d\theta - A = 0$ yields the positive sign in front of the line integral).

\begin{prop}[{\cite[Proposition~1]{CanoEllip2}}]
Let $X = (a_1,a_2,a_3)$ be a smooth vector field on $\mathbb{R}^3$, interpreted as a magnetic vector potential, and endow the trivial principal bundle $P = \mathbb{R}^3 \times S^1$ with the connection $\varphi := d\theta - (a_1\,dx + a_2\,dy + a_3\,dz)$. Let $c \colon [0,L] \to \mathbb{R}^3$ be a smooth closed Jordan curve parametrized by arc length. Then the complex torus $c^*P$ is biholomorphic to $\mathbb{C}/\Lambda$, where $\Lambda$ is the lattice
\[
\Lambda = 2\pi\mathbb{Z} + \left(\int_c X \cdot d\mathbf{s} + iL\right)\mathbb{Z}.
\]
\end{prop}

In terms of the modular map~\eqref{eq:The map}, for any fixed curvature $\Omega = -i\,d(a_1\,dx + a_2\,dy + a_3\,dz)$ and any surface $\Sigma \subset \mathbb{R}^3$ with $\partial\Sigma = c$, Stokes' theorem gives $\int_c X \cdot d\mathbf{s} = \iint_\Sigma \mathrm{curl}(X) \cdot d\mathbf{S}$, so the image $\Psi_c(\mathscr{A}_\Omega/\mathscr{G})$ consists of the single point
\[
\Psi_c(\mathscr{A}_\Omega/\mathscr{G}) = \left\{\left[\frac{1}{2\pi}\iint_\Sigma \mathrm{curl}(X) \cdot d\mathbf{S} + i\frac{L}{2\pi}\right]\right\} \in \mathbb{H}/\mathrm{SL}(2,\mathbb{Z}).
\]
Notice that if we fix a non-zero uniform magnetic field (for instance, $\mathrm{curl}(X) = (0,0,1)$ with $X = \frac{1}{2}(-y,x,0)$) and allow the Jordan curve $c \subset \mathbb{R}^3$ to vary, then unlike on $S^2$, there is no upper bound on $L$ for a given magnetic flux (a curve of arbitrarily large length $L$ can enclose any prescribed flux by oscillating or lying partly in planes parallel to the magnetic field). Consequently, varying $c \subset \mathbb{R}^3$ already realizes every elliptic curve in $\mathbb{H}/\mathrm{SL}(2,\mathbb{Z})$.
%------------------------------------------------------------------------------------------------
%------------------------------------------------------------------------------------------------
\subsection{The two-dimensional sphere}\label{sec: sphere}
As noted earlier, the first Chern class $c_1 \colon \mathrm{Pic}(M) \to H^2(M,\mathbb{Z})$ classifies complex line bundles over $M$ up to isomorphism. Over $M = S^2$, where $H^2(S^2,\mathbb{Z}) \cong \mathbb{Z}$, let $P := (\pi \colon S^3 \to S^2)$ be the Hopf fibration and let $\mathcal{L}$ be its associated Hermitian line bundle via the standard representation of $U(1)$ on $\mathbb{C}$. Every Hermitian line bundle over $S^2$ is then isomorphic to a tensor power $\mathcal{L}^{\otimes k}$ ($k \in \mathbb{Z}$, with $\mathcal{L}^{\otimes (-k)} := (\mathcal{L}^*)^{\otimes k}$ for $k > 0$), whose unit circle bundle we denote by $P^{\otimes k}$.

In Pinkall's classical construction~\cite{Pinkall}, one restricts to the standard Hopf bundle ($k = 1$) equipped with the round metric on $S^2$ and its canonical homogeneous connection $\varphi$. For a simple closed curve $c \subset S^2$ of length $L$ enclosing signed area $A$, the spherical isoperimetric inequality $L^2 \ge A(4\pi - A)$ constrains the attainable pairs $(A,L)$, and allows Pinkall to prove that every conformal class of a $2$--torus is still realized. In the following proposition, originally stated in~\cite[Proposition~2]{CanoEllip2}, we extended this computation to arbitrary tensor powers $P^{\otimes k}$ ($k \neq 0$) endowed with the induced homogeneous connections $\varphi^{\otimes k}$:

\begin{prop}
Let $P := (\pi \colon S^3 \to S^2)$ be the Hopf fibration, endowed with the connection $1$--form $\varphi$ inherited from the round metric of $S^3$. For every $k \in \mathbb{Z} \setminus \{0\}$, every conformal class of a compact Riemann surface of genus $1$ arises as the pullback $c^*(P^{\otimes k})$ endowed with the connection $\varphi^{\otimes k}$ along a smooth Jordan curve $c \subset S^2$ via Lemma~\ref{lem: torus associated to connection}. Moreover, if $c$ has signed area $A$ and Riemannian length $L$, the complex torus $c^*(P^{\otimes k})$ is biholomorphic to $\mathbb{C}/\bigl(2\pi\mathbb{Z} + (L/2 + i k A/2)\mathbb{Z}\bigr)$.
\end{prop}
Since $H^1(S^2,\mathbb{R}) = 0$ (and every Jordan curve $c \subset S^2$ bounds an embedded disk $D \subset S^2$), the holonomy along $c$ depends solely on the curvature $2$--form $F^\nabla$ via Stokes' theorem, regardless of the choice of connection within its curvature class.
%---------------------------------------------------------------------------------------------------
%---------------------------------------------------------------------------------------------------
%---------------------------------------------------------------------------------------------------
\subsection{The torus}\label{sec: torus}
In this subsection we analyze the modular map $\Psi_c$ on the flat two-torus $M := \mathbb{R}^2/\mathbb{Z}^2$. In Section~\ref{sec:trivial bundle torus} we study the trivial Hermitian line bundle over $M$ along closed geodesics, and in Section~\ref{sec:nontrivial bundle torus} we extend the analysis to non-trivial line bundles $L_k \to M$ of arbitrary first Chern class $k \in \mathbb{Z}$.

%---------------------------------------------------------------------------------------------------
\subsubsection{The trivial bundle}\label{sec:trivial bundle torus}
Consider the trivial Hermitian line bundle $\pi \colon M \times \mathbb{C} \to M$, $\pi(m,z) = m$, over the torus $M := \mathbb{R}^2/\mathbb{Z}^2$, where $\mathbb{Z}^2$ acts on $\mathbb{R}^2$ by translations and $M$ is endowed with the flat Riemannian metric $g_0$ inherited from the Euclidean metric on $\mathbb{R}^2$.

The real $1$--forms $dx, dy \in \Omega^1(\mathbb{R}^2,\mathbb{R})$ are $\mathbb{Z}^2$--invariant and descend to closed, non-exact $1$--forms on $M$ (still denoted $dx, dy$) whose cohomology classes span $H^1(M,\mathbb{R})$. Under the de Rham isomorphism, $H^1(M, 2\pi i\mathbb{Z})$ identifies with $\{ai\,dx + bi\,dy : a,b \in 2\pi\mathbb{Z}\}$, yielding a canonical identification
\[
\frac{H^1(M, i\mathbb{R})}{H^1(M, 2\pi i\mathbb{Z})} \cong \mathbb{R}^2 / (2\pi\mathbb{Z})^2.
\]
Applying Proposition~\ref{Prop: AOmega como cohom} to any curvature fiber $\mathscr{A}_\Omega$ on $M$ immediately gives the following parameterization.

\begin{prop}\label{Prop:Parametrization AOmega}
Let $\nabla_0$ be a fixed metric connection on a Hermitian line bundle $\mathcal{L} \to M$ with curvature $2$--form $\Omega$. The map $\mu \colon \mathbb{R}^2/(2\pi\mathbb{Z})^2 \to \mathscr{A}_{\Omega}/\mathscr{G}$ defined by
\[
\mu([a,b]) := [\nabla_0 + ia\,dx + ib\,dy], \qquad a,b \in \mathbb{R},
\]
is a bijection.
\end{prop}

We first apply Proposition~\ref{Prop:Parametrization AOmega} to the trivial line bundle $M \times \mathbb{C}$ with reference connection $\nabla_0 = d$ (so $\Omega = 0$), writing $\nabla_{a,b} := d + ia\,dx + ib\,dy$. For the basic closed geodesic $c(t) = [(t,0)]$, $t \in [0,1]$, of length $L = 1$, the $\nabla_{a,b}$--horizontal lift starting at $1$ is $\tilde{c}(t) = e^{-iat}$, giving $\mathrm{Hol}_c(\nabla_{a,b}) = e^{-ia}$. Thus, as $[a,b]$ varies over $\mathbb{R}^2/(2\pi\mathbb{Z})^2$, the image of $\Psi_c$ in $\mathbb{H}/\mathrm{SL}(2,\mathbb{Z})$ is the horizontal segment
\[
\Psi_c(\mathscr{A}_0/\mathscr{G}) = \left\{\left[\frac{a}{2\pi} + \frac{i}{2\pi}\right] : a \in [0,2\pi]\right\}.
\]

More generally, the primitive closed geodesics of $(M, g_0)$ passing through $[(0,0)]$ are the projections of the line segments $\tilde{c}_{m,n}(t) = (nt, mt)$, $t \in [0,1]$, where $(m,n) \in \mathbb{Z}^2 \setminus \{(0,0)\}$ are coprime integers ($\gcd(m,n) = 1$). The geodesic $c_{m,n}$ has Riemannian length $L = \sqrt{m^2+n^2}$, and parallel transport along $\tilde{c}_{m,n}$ yields
\[
\mathrm{Hol}_{c_{m,n}}(\nabla_{a,b}) = \exp\left(-i\int_{\tilde{c}_{m,n}} (a\,dx + b\,dy)\right) = e^{-i(an + bm)}.
\]
By~\eqref{eq:The map}, the induced map $\Psi_{c_{m,n}} \circ \mu$ on $\mathbb{R}^2/(2\pi\mathbb{Z})^2$ is given by
\begin{equation}\label{eq:Psi_cmn_trivial}
\Psi_{c_{m,n}}([a,b]) = \left[\frac{an + bm}{2\pi} + i\frac{\sqrt{m^2+n^2}}{2\pi}\right].
\end{equation}
In particular, before passing to the $\mathrm{SL}(2,\mathbb{Z})$--quotient, two gauge classes $[a,b]$ and $[a',b']$ in $\mathbb{R}^2/(2\pi\mathbb{Z})^2$ define the same lattice parameter in $\mathbb{H}$ along $c_{m,n}$ if and only if $n(a - a') + m(b - b') \in 2\pi\mathbb{Z}$, which defines a $1$--dimensional subtorus (a Kronecker foliation leaf) of $\mathscr{A}_0/\mathscr{G}$.

If we rescale the flat metric $g_0$ on $M$ to $g := 4\pi^2 g_0$, the Riemannian length of $c_{m,n}$ becomes $2\pi\sqrt{m^2+n^2}$, and Lemma~\ref{lem: torus associated to connection} associates to $\nabla_{a,b}$ the elliptic curve
\begin{equation}\label{eq: tori complex multiplica}
E_{m,n}(a,b) := \mathbb{C} \Big/ \left( \mathbb{Z} + \left( \frac{an+bm}{2\pi} + i\sqrt{m^2+n^2} \right)\mathbb{Z} \right).
\end{equation}
Recall that an elliptic curve $\mathbb{C}/(\mathbb{Z} + \tau\mathbb{Z})$ ($\tau = x + iy \in \mathbb{H}$) has \emph{complex multiplication} (CM)---meaning that its endomorphism ring $\mathrm{End}(E)$ strictly contains $\mathbb{Z}$---if and only if $\tau$ generates an imaginary quadratic field, which is equivalent to requiring both $x \in \mathbb{Q}$ and $y^2 \in \mathbb{Q}$ (so that $A\tau^2 + B\tau + C = 0$ for integers $A = q^2, B = -2pq, C = p^2 + q^2 y^2$ when $x = p/q$). Because $y^2 = m^2 + n^2 \in \mathbb{Z} \subset \mathbb{Q}$ automatically holds for $E_{m,n}(a,b)$, the curve $E_{m,n}(a,b)$ has complex multiplication if and only if the normalized holonomy angle $\frac{an+bm}{2\pi}$ is rational. (While CM curves carry rich arithmetic structure---such as algebraic $j$--invariants and explicit class field theory for imaginary quadratic fields via Kronecker's \emph{Jugendtraum}---here we simply record this clean characterization within our family.)

We summarize the results for the trivial bundle in the following proposition.

\begin{figure}[h!]
    \centering
    \includegraphics[width=0.8\textwidth]{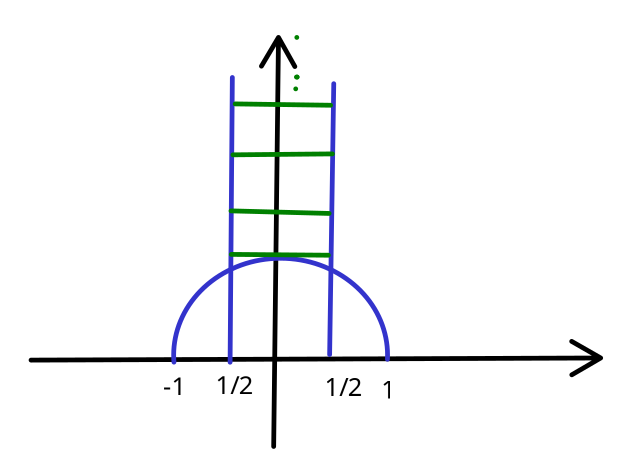}
    \caption{The green segments represent the images $\Psi_{c_{m,n}}(\mathscr{A}_0/\mathscr{G})$ in a fundamental domain of $\mathbb{H}/\mathrm{SL}(2,\mathbb{Z})$ as the connection varies over the trivial line bundle on $T^2$ for different primitive closed geodesics $c_{m,n}$.}
    \label{fig:mi_grafico}
\end{figure}

\begin{prop}\label{Prop:torus trivial bundle}
Let $M := \mathbb{R}^2/\mathbb{Z}^2$ be endowed with the flat Euclidean metric $g_0$, and let $(m,n) \in \mathbb{Z}^2 \setminus \{(0,0)\}$ with $\gcd(m,n) = 1$, with $c_{m,n}(t) = [(nt,mt)]$, $t \in [0,1]$, denoting the corresponding primitive closed geodesic.
\begin{enumerate}
    \item[\textnormal{i)}] On the flat curvature fiber $\mathscr{A}_0/\mathscr{G} \cong \mathbb{R}^2/(2\pi\mathbb{Z})^2$ of the trivial bundle $M \times \mathbb{C}$, the modular map is given by
    \[
    \Psi_{c_{m,n}}([a,b]) = \left[\frac{an+bm}{2\pi} + i\frac{\sqrt{m^2+n^2}}{2\pi}\right].
    \]
    \item[\textnormal{ii)}] Under the rescaled flat metric $4\pi^2 g_0$, the elliptic curve $E_{m,n}(a,b)$ in~\eqref{eq: tori complex multiplica} has complex multiplication if and only if $\frac{an+bm}{2\pi} \in \mathbb{Q}$.
\end{enumerate}
\end{prop}
Figure~\ref{fig:mi_grafico} illustrates the image of $\Psi_{c_{m,n}}(\mathscr{A}_0/\mathscr{G})$ inside a fundamental domain of $\mathbb{H}/\mathrm{SL}(2,\mathbb{Z})$ for fixed $g_0$ and varying coprime pairs $(m,n)$: each geodesic $c_{m,n}$ contributes a horizontal segment at height $\frac{\sqrt{m^2+n^2}}{2\pi}$ (folded into the fundamental domain by $\mathrm{SL}(2,\mathbb{Z})$). In accordance with Theorem~\ref{thm:dichotomy_Garsia}(2), if we further allow conformal rescalings $g = \lambda^2 g_0$ ($\lambda > 0$), then $\Psi_{c_{m,n}}$ covers the entire modular curve $\mathbb{H}/\mathrm{SL}(2,\mathbb{Z})$ even for a single fixed primitive geodesic $c_{m,n}$ (for instance, $c_{0,1}$).
%---------------------------------------------------------------------------------------------------
\subsubsection{Non-trivial line bundles over the torus}\label{sec:nontrivial bundle torus}
Isomorphism classes of complex line bundles over $M := \mathbb{R}^2/\mathbb{Z}^2$ are classified by their first Chern number $c_1(L_k) = k \in \mathbb{Z} \cong H^2(M;\mathbb{Z})$. Following the universal cover construction in Section~\ref{Sec:general th constuct line b}, for each $k \in \mathbb{Z}$ we realize $L_k$ explicitly as the quotient
\begin{equation}\label{eq: line bundle torus}
L_k := (\mathbb{R}^2 \times \mathbb{C}) / \mathbb{Z}^2,
\end{equation}
where $n = (n_1, n_2) \in \mathbb{Z}^2$ acts on $((x_1, x_2), z) \in \mathbb{R}^2 \times \mathbb{C}$ by
\[
(n_1,n_2) \cdot \bigl((x_1, x_2), z\bigr) := \bigl((x_1 + n_1, x_2 + n_2),\, \rho_{(n_1, n_2)}(x_1, x_2)\,z\bigr),
\]
with unitary $1$--cocycle $\rho_{(n_1,n_2)} \colon \mathbb{R}^2 \to U(1)$ given by
\begin{equation}\label{eq: cocycle in torus}
\rho_{(n_1, n_2)}(x_1, x_2) := e^{-2\pi i k n_2 x_1}.
\end{equation}
One checks directly that $$\rho_{(n_1+m_1, n_2+m_2)}(x_1,x_2) = \rho_{(n_1,n_2)}(x_1+m_1,x_2+m_2)\,\rho_{(m_1,m_2)}(x_1,x_2),$$ so~\eqref{eq: cocycle cond} holds and~\eqref{eq: line bundle torus} defines a smooth line bundle over $M$. Moreover, because $|\rho_{(n_1,n_2)}(x_1,x_2)| = 1$, the standard Hermitian metric $\tilde{h}(z,w) = z\bar{w}$ on $\mathbb{C}$ descends to a Hermitian metric $h$ on $L_k$.

To endow $(L_k, h)$ with a canonical metric connection $\nabla_k$, consider on $\mathbb{R}^2 \times \mathbb{C}$ the connection $\tilde{\nabla}_k := d + i\tilde{A}_k$, where $\tilde{A}_k \in \Omega^1(\mathbb{R}^2,\mathbb{R})$ is the real $1$--form
\[
\tilde{A}_k := 2\pi k x_2\,dx_1.
\]
For every $(n_1,n_2) \in \mathbb{Z}^2$, we have
\[
(n_1,n_2)^*\tilde{A}_k = 2\pi k(x_2 + n_2)\,dx_1 = \tilde{A}_k + 2\pi k n_2\,dx_1 = \tilde{A}_k + i\,\rho_{(n_1,n_2)}^{-1}\,d\rho_{(n_1,n_2)},
\]
so $\tilde{A}_k$ satisfies the equivariance condition~\eqref{eq: connection general theory} and hence descends to a metric connection $\nabla_k$ on $L_k$. Its curvature $2$--form is
\[
\Omega_k := F^{\nabla_k} = i\,d\tilde{A}_k = 2\pi i k\,dx_2 \wedge dx_1 = -2\pi i k\,dx_1 \wedge dx_2,
\]
whose first Chern number with respect to the standard orientation $dx_1 \wedge dx_2$ on $M$ is indeed $\frac{i}{2\pi}\int_M \Omega_k = k$.

We now compute $\Psi_{c_{m,n}}$ on the curvature fiber $\mathscr{A}_{\Omega_k}/\mathscr{G}$ along a primitive closed geodesic $c_{m,n}(t) = [(nt, mt)]$, $t \in [0,1]$ ($\gcd(m,n) = 1$). Lifting $c_{m,n}$ to $\tilde{c}_{m,n}(t) = (nt, mt)$ in $\mathbb{R}^2$, we have $\tilde{c}_{m,n}(1) = (n,m) + \tilde{c}_{m,n}(0)$ and $\rho_{(n,m)}(0,0) = 1$. Formula~\eqref{eq:Holonomy gral} therefore gives
\[
\mathrm{Hol}_{c_{m,n}}(\nabla_k) = \rho_{(n,m)}(0,0)^{-1}\exp\left(-i\int_0^1 2\pi k (mt)(n\,dt)\right) = \exp(-i\pi k mn) = (-1)^{kmn}.
\]
By Proposition~\ref{Prop:Parametrization AOmega}, an arbitrary connection in $\mathscr{A}_{\Omega_k}$ has the form $\nabla_k + ia\,dx_1 + ib\,dx_2$ with $[a,b] \in \mathbb{R}^2/(2\pi\mathbb{Z})^2$, and its holonomy along $c_{m,n}$ acquires the additional phase $\exp(-i(an + bm))$. Consequently,
\begin{equation}\label{eq:Psi_Lk_geodesic}
\Psi_{c_{m,n}}([\nabla_k + ia\,dx_1 + ib\,dx_2]) = \left[\frac{an + bm - \pi k mn}{2\pi} + i\frac{\sqrt{m^2+n^2}}{2\pi}\right].
\end{equation}
Thus, relative to the trivial bundle ($k=0$), the non-trivial Chern class $k$ shifts the holonomy angle by $-\pi k mn$, while varying $[a,b] \in \mathbb{R}^2/(2\pi\mathbb{Z})^2$ still sweeps out the entire horizontal line at height $\frac{\sqrt{m^2+n^2}}{2\pi}$, confirming Theorem~\ref{thm:dichotomy_Garsia}(2).

Finally, we illustrate Proposition~\ref{prop:transformation_laws}(2) by varying the curve within a fixed homology class on $(L_k, \nabla_k)$. Consider the family of parallel closed geodesics $c_y(t) := [(t, y)]$, $t \in [0,1]$, indexed by $y \in [0,1)$, all homologous to $c_{0,1}(t) = [(t,0)]$ and each of length $L = 1$. Along the lift $\tilde{c}_y(t) = (t, y)$, parallel transport satisfies $\tilde{z}'(t) + 2\pi i k y\,\tilde{z}(t) = 0$ with $\tilde{z}(0) = 1$, yielding $\tilde{z}(t) = \exp(-2\pi i k y t)$ and hence
\[
\mathrm{Hol}_{c_y}(\nabla_k) = \exp(-2\pi i k y), \qquad \Psi_{c_y}(\nabla_k) = \left[-ky + \frac{i}{2\pi}\right].
\]
Notice that for $k \neq 0$, varying the vertical position $y \in [0,1)$ of the loop $c_y$ sweeps out the horizontal segment at height $\frac{1}{2\pi}$ a total of $|k|$ times because the curvature flux across the cylinder $[0,1] \times [0,y]$ is $\int_{[0,1]\times[0,y]} \Omega_k = 2\pi i k y$ (in exact agreement with~\eqref{eq:Psi_homologous_curves}). Under the rescaled flat metric $4\pi^2 g_0$, Lemma~\ref{lem: torus associated to connection} associates to $(c_y, \nabla_k)$ the elliptic curve $\mathbb{C}/(\mathbb{Z} + (-ky + i)\mathbb{Z})$, which has complex multiplication if and only if $ky \in \mathbb{Q}$.
%//////////////////////////////////////////////////////////////////////////////////////////////////////////////
\section{Concluding remarks and future directions}\label{sec:conclusions}

In this work, we have formalized the modular map $\Psi_c \colon \mathscr{A}_{\Omega}/\mathscr{G} \to \mathbb{H}/\mathrm{SL}(2,\mathbb{Z})$ associated with a Hermitian line bundle over a Riemannian manifold $(M,g)$ and a smooth Jordan curve $c \subset M$, establishing a sharp dichotomy governed by the homology class $[c] \in H_1(M,\mathbb{Z})$ (Theorem~\ref{thm:dichotomy_Garsia}). While homologically trivial curves enforce rigidity---reducing the variation of $\Psi_c$ on fixed-curvature fibers to a single point and tying the modular parameter to enclosed curvature flux---non-trivial homology classes unlock flat holonomy moduli parameterized by $H^1(M,i\mathbb{R})/H^1(M,2\pi i\mathbb{Z})$, allowing $\Psi_c$ to sweep out full horizontal lines in the upper half-plane even when the curvature and the base curve are held fixed.
\\
\\
Two natural directions emerge directly from this framework:
\begin{enumerate}
    \item \textbf{Asymptotic behavior and the Deligne--Mumford compactification $\overline{\mathcal{M}}_{1,1}$.}
    The moduli space of smooth elliptic curves $\mathcal{M}_{1,1} \cong \mathbb{H}/\mathrm{SL}(2,\mathbb{Z})$ admits a canonical compactification $\overline{\mathcal{M}}_{1,1} = \mathcal{M}_{1,1} \cup \{[\infty]\} \cong \mathbb{P}^1(\mathbb{C})$, obtained by adjoining a single cusp $[\infty]$ corresponding to the singular nodal cubic curve (whose normalization is $\mathbb{C}^*$). Within our gauge-theoretic construction, where $\tau = \frac{-\alpha(\nabla) + iL}{2\pi}$, approaching the boundary of $\mathcal{M}_{1,1}$ corresponds to two distinct geometric degenerations:
    \begin{itemize}
        \item \emph{Infinite length limit ($L \to +\infty$):} As illustrated in Figure~\ref{fig:mi_grafico} along sequences of primitive closed geodesics $c_{m,n}$ on $T^2$ with $m^2+n^2 \to \infty$, we have $\mathrm{Im}(\tau) = \frac{L}{2\pi} \to +\infty$ uniformly in the connection $\nabla$. Hence $\Psi_{c_{m,n}}(\nabla)$ converges unconditionally to the nodal cusp $[\infty] \in \overline{\mathcal{M}}_{1,1}$.
        \item \emph{Curve collapse ($L \to 0^+$):} When the curve $c$ shrinks to a point while $\alpha(\nabla)$ is held fixed, $\tau$ approaches the real boundary $\mathbb{R} \subset \partial\mathbb{H}$. If the holonomy is rational ($\alpha(\nabla) \in 2\pi\mathbb{Q}$), an element of $\mathrm{SL}(2,\mathbb{Z})$ maps $-\frac{\alpha(\nabla)}{2\pi}$ to $\infty$, so $[\tau]$ again converges to the nodal curve $[\infty]$. By contrast, when $\alpha(\nabla) \notin 2\pi\mathbb{Q}$, the geodesic ray $\tau(L) = -\frac{\alpha(\nabla)}{2\pi} + i\frac{L}{2\pi}$ projects to an equidistributed trajectory in $\mathbb{H}/\mathrm{SL}(2,\mathbb{Z})$ as $L \to 0^+$, obstructing a continuous extension of $\Psi_c$ across collapsed curves with irrational holonomy.
    \end{itemize}
    Clarifying how singular connections or pinched circle bundles model the nodal curve $[\infty]$ directly is an intriguing problem for future study.

    \item \textbf{Higher-genus hyperbolic surfaces.}
    When $(M,g)$ is a closed hyperbolic surface of genus $g \ge 2$, the cohomology torus $H^1(M,i\mathbb{R})/H^1(M,2\pi i\mathbb{Z})$ has real dimension $2g$, and primitive closed geodesics form a rich infinite family whose lengths grow asymptotically according to the prime geodesic theorem. Extending the explicit cocycle calculations of Section~\ref{sec: torus} to Fuchsian quotients $\mathbb{H}^2/\Gamma$ via fundamental polygon side-pairings will reveal how the hyperbolic length spectrum and flat $U(1)$--characters jointly populate $\mathbb{H}/\mathrm{SL}(2,\mathbb{Z})$.
\end{enumerate}
Taken together, these perspectives show that the modular map $\Psi_c$ acts as a concrete bridge between Riemannian gauge theory and classical complex geometry, translating topological and metric invariants of line bundles over a manifold into arithmetic and modular properties of elliptic curves.
%//////////////////////////////////////////////////////////////////////////////////////////////////////////////%//////////////////////////////////////////////////////////////////////////////////////////////////////////////
%------------------------------------------------------------------------------------------------------
\bibliographystyle{alpha}

\end{document}